\documentclass[11pt,a4paper]{article}
\usepackage[T1]{fontenc}
\usepackage{lmodern,amsmath,amssymb,amsthm,microtype}
\usepackage[hmargin=27mm,vmargin=24mm]{geometry}
\usepackage{booktabs}
\usepackage{xcolor}
\usepackage{tikz}
\usetikzlibrary{arrows.meta}
\definecolor{ink}{RGB}{19,61,98}
\usepackage[colorlinks=true,linkcolor=ink,citecolor=ink,urlcolor=ink,
  pdftitle={List 3-coloring graphs with no long induced paths},
  pdfauthor={Shenwei Huang and Yidong Zhou}]{hyperref}

\newtheorem{theorem}{Theorem}[section]
\newtheorem{lemma}[theorem]{Lemma}
\newtheorem{claim}{Claim}[theorem]
\newtheorem{corollary}[theorem]{Corollary}
\newtheorem{proposition}[theorem]{Proposition}
\newcommand{\W}{\mathcal W}
\newcommand{\D}{\mathcal D}
\newcommand{\C}{\mathcal C}
\newcommand{\adj}{\operatorname{adj}}
\newcommand{\net}{\operatorname{net}}
\newcommand{\CP}{\mathcal P}
\newcommand{\proofstep}[1]{\par\smallskip\noindent\textit{#1.}\enspace\ignorespaces}
\newenvironment{subproof}[1][Proof of the claim]
  {\begin{proof}[#1]}
  {\end{proof}}
\begin{document}

\begin{center}
    {\LARGE\bfseries
    List $3$-coloring
$P_t$-free graphs in polynomial time\par}

    \vspace{12pt}
    {\large
    Shenwei Huang$^{1}$ and Yidong Zhou$^{2}$\par}

    \vspace{8pt}
    {\small
    $^{1}$School of Mathematical Sciences and LPMC, Nankai University, Tianjin 300071, P.R.~China. Email: {\tt shenweihuang@nankai.edu.cn}.\par
    }

    \vspace{5pt}
    {\small
    $^{2}$College of Computer Science, Nankai University, Tianjin 300350, China.\par}

    \vspace{8pt}
    {\small 1 January 2027\par}
\end{center}

\begin{abstract}
We resolve a long-standing open problem on the complexity of list
$3$-coloring $P_t$-free graphs, which has been noted as an open question
by several researchers, including Chudnovsky, Fomin, and Seymour.
We give a deterministic polynomial-time algorithm for this problem: for
every fixed integer $t$, the running time is $n^{O(t^{12}\log^4 t)}$. 
Combined with known results,
this yields a complete classification of the computational complexity of
$3$-coloring $H$-free graphs for every fixed graph $H$.

Each state of our dynamic program records a connected vertex set and the
colors on its boundary. We show that a solution, if one exists, admits a
recursive decomposition in which each boundary coloring can be recovered
by propagating the colors of polynomially many monochromatic sets. To
find these sets without knowing the solution, we combine tools from
several areas of mathematics: the Sauer--Shelah lemma from
combinatorics, a sampling argument from statistical learning theory, the
finite minimax theorem from game theory, and the Lov\'asz local lemma
from probabilistic combinatorics. These tools keep the number of
candidate sets used at each step small and thus bound the number of
states of the dynamic program. The probabilistic arguments enter only
the proof of correctness.
\end{abstract}

\section{Introduction}\label{sec:intro}

All graphs are finite and simple. For a graph $H$, a graph $G$ is
\emph{$H$-free} if no induced subgraph of $G$ is isomorphic to $H$.
Write $P_t$ for the path on $t$ vertices. For every fixed $t$, can
one decide in polynomial time whether a $P_t$-free graph admits a
proper $3$-coloring? 
Broersma, Fomin, Golovach, and Paulusma
\cite{BFGP}
listed this as an open problem.
Groenland, Okrasa, Rz\k{a}\.zewski, Scott, Seymour and Spirkl
~\cite{GORS} highlighted this
problem for $t\ge8$, and Chudnovsky, Huang, Spirkl, and
Zhong~\cite[Question~1]{CHSZ} explicitly asked the general question.

We answer this question for the more general list problem. A
\emph{list assignment} $L$ on $G$ assigns to each vertex $v$ a set
$L(v)\subseteq\{1,2,3\}$. An \emph{$L$-coloring} is a map
$f\colon V(G)\to\{1,2,3\}$ such that $f(v)\in L(v)$ for every
vertex $v$ and $f(u)\ne f(v)$ for every edge $uv$. Ordinary
$3$-coloring is the special case in which every list is $\{1,2,3\}$.

\paragraph{Background.}
Karp~\cite{Karp} proved that deciding whether a graph is $k$-colorable
is NP-complete when $k$ is part of the input. The problem remains
NP-complete for $k=3$, even on graphs of maximum degree four~\cite{GJS}.
For a survey of the complexity of coloring graphs with forbidden
induced subgraphs, see Golovach et al.~\cite{GolovachSurvey}.

To see why paths are central to the classification, recall that
a \emph{linear forest} is a disjoint union of paths, possibly including
isolated vertices. Every linear forest is an induced subgraph of
some path. 
It is known that the 3-coloring problem is NP-complete for $H$-free graphs if $H$ contains a cycle by Kami\'nski and
    Lozin~\cite[Theorem~2.3]{KaminskiLozin}  or is a forest and contains a claw
by   Holyer~\cite{Holyer}. So the problem admits a polynomil-time algorithm for $H$-free graphs only if $H$ is a linear forest.
Bonomo et al.~\cite{P7} gave a polynomial-time algorithm for list
$3$-coloring $P_7$-free graphs. For every fixed $t$, Pilipczuk,
Pilipczuk, and Rz\k{a}\.zewski~\cite[Theorem~2 and Section~3.1]{PPR}
gave an $n^{O_t(\log^2 n)}$-time algorithm for $3$-coloring $P_t$-free
graphs. Their algorithm also handles lists and costs assigned to
vertex--color pairs. More recently, Huang and Zhou~\cite{HZ} and 
Xiao~\cite{Xiao} gave polynomial-time algorithms for list $3$-coloring
$P_9$-free graphs.

We extend the polynomial-time bound to every fixed $t$.

\begin{theorem}\label{main}
    For every fixed positive integer $t$, there is a deterministic
    polynomial-time algorithm that, given a $P_t$-free graph $G$ and
    a list assignment $L$, returns an $L$-coloring of $G$ or determines
    that none exists. For $t\ge3$, the running time is at most
    $(n+2)^{O(t^{12}\log^4 t)}$, where $n=|V(G)|$.
\end{theorem}

An immediate corollary is the following dichotomy for the complexity of 3-coloring for $H$-free graphs.

\begin{corollary}\label{dichotomy}
    For every fixed linear forest $H$, ordinary and list $3$-coloring
    are polynomial-time solvable on $H$-free graphs. For every other
    fixed graph $H$, both decision problems are NP-complete on
    $H$-free graphs.
\end{corollary}

Theorem~\ref{main} gives an XP algorithm with parameter $t$.
Rz\k{a}\.zewski~\cite{Rz} proved that ordinary $3$-coloring on
$P_t$-free graphs is $\mathrm{W}[1]$-hard when parameterized by $t$.
The same holds for the list problem by taking full lists. Thus,
unless $\mathrm{FPT}=\mathrm{W}[1]$, neither problem admits an
algorithm with running time $g(t)n^{O(1)}$ for a computable
function $g$. This shows that the XP class is the best possible
parameterized complexity guarantee for these problems: an XP
algorithm is optimal in this sense, while the exact growth of the
exponent of $n$ as a function of $t$ remains open.

\paragraph{Proof overview.}
A state of our dynamic program consists of a connected vertex set
$U$ and a coloring of its boundary $N(U)$, the vertices outside $U$
that have a neighbor in $U$. If we knew how to color a nonempty set
$S\subseteq U$, then each component of $G[U\setminus S]$ could be
handled separately. Its boundary would lie in $N(U)\cup S$.
The difficulty is to generate only polynomially many states while
retaining enough of them to recover a solution whenever one exists.

Suppose for the analysis that an $L$-coloring $f$ exists. If two
neighbors of an uncolored vertex have distinct colors, the vertex
must receive the third color. This propagation rule lets us specify
many boundary colors by prescribing a single color on each of a few
monochromatic sets. The proof has three main steps.

\begin{enumerate}
    \item \emph{Finding sets that can be enumerated.}
    In a $3$-colorable $P_t$-free graph, the Sauer--Shelah lemma
    bounds the number of distinct traces of neighborhoods on a
    sequence of vertices (Lemma~\ref{trace}). We combine this bound
    with a sampling argument (Lemma~\ref{sample}) to choose a family
    $\W$ of monochromatic sets and a partition of each member
    (Section~\ref{sec:family}). Although these choices depend on $f$,
    the family $\W$ lies in a polynomial-size family $\C$ that
    depends only on $G$ and $t$.

    \item \emph{Separating weighted parts.}
    Assign weights of total mass one to the parts of the chosen
    partitions. By Theorem~\ref{balance}, we can prescribe colors on
    a bounded number of members of $\W$ so that, after propagation,
    every remaining component misses parts of total weight at least
    $10^{-6}$. Otherwise, minimax would give a distribution on
    rules for joining random parts by induced paths. The Lov\'asz
    local lemma would then let us join consecutive paths while
    avoiding all contacts between nonconsecutive ones, producing
    an induced $P_t$.

    \item \emph{Keeping descriptions short.}
    After propagation, further prescriptions outside a remaining
    component do not affect propagation inside it
    (Lemma~\ref{forget}). We use this fact to discard old parts
    separately for each child. We charge each set a cost logarithmic
    in the number of retained parts. The resulting bound on the
    total cost is independent of the recursion depth (Lemma~\ref{step}).
\end{enumerate}

Section~\ref{sec:algorithm} turns these steps into a deterministic
algorithm. It enumerates whole candidates and their colors. The
partitions and their weights serve only to prove that the table
contains all states needed for some successful sequence of choices.
Table~\ref{tab:parameters} collects the parameters used in the proof.

\begin{table}[htbp]
\centering
\caption{Parameters for $t\ge3$, grouped by role. The function
$\net$ is defined in Section~\ref{sec:tests}.}
\label{tab:parameters}
\small
\renewcommand{\arraystretch}{1.32}
\begin{tabular}{@{}ll@{}}
\toprule
Role & Definition \\
\midrule
Neighborhood estimates & $a=1/(10^6t^3),\quad c=a/96,\quad \xi=10^{-4}$ \\
Trace bound & $d_0=2t+2$ \\
Sample sizes & $m=\net(d_0,8c),\quad M=\net(2d_0,c\xi)$ \\
Parts and incidence traces & $J=(M+1)^{d_0},\quad d_1=d_0\lceil\log_2(m+3)\rceil+1$ \\
Mass thresholds & $\rho=c^2,\quad\theta=10^{-6},\quad\lambda=\theta\rho$ \\
Separation bound & $h=\net(d_1,\lambda)$ \\
Description cost & $L_*=1+\lceil\log_2 J\rceil,\quad b=\lceil4(h+1)L_*/\theta\rceil$ \\
Enumeration bound & $N=n+2,\quad P_0=N^{(2m+6)(b+h+1)}$ \\
\bottomrule
\end{tabular}
\end{table}

\section*{Use of generative AI} 

The proof presented in this paper was developed through a series of
discussions with ChatGPT-6.3 Arsta (OpenAI).  ChatGPT-6.3 Arsta was also used to
assist with editing the manuscript and checking the gramma.  The entire proof has been formally verified in Lean~4.
The authors have independently verified all arguments and revised the paper for human readability throughout. 
The authors  take full responsibility
for the content of the paper.

\section{Sampling and neighborhood traces}\label{sec:tests}

We first prove two tools for finite set systems. The first converts a choice of a row for each column distribution
into a single distribution on rows that works for all columns. The second
gives a short sample that distinguishes sets of large measure from
sets of small measure. Together with a bound on neighborhood traces,
these tools will allow us to work with an explicit family of candidate
sets.

All distributions in this paper are probability distributions on
finite sets. For a distribution $p$ on $\Omega$ and a set
$X\subseteq\Omega$, write $p(X)=\sum_{x\in X}p(x)$.

\begin{samepage}
The following form of von Neumann's minimax theorem~\cite{vN}
will be useful. We include a proof for completeness.

\begin{lemma}[Finite minimax]\label{minimax}
    Let $M=(M_{ij})$ be a real matrix with finite nonempty row and
    column sets $R$ and $C$, and let $u\in\mathbb R$.
    Suppose that for every distribution $\sigma$ on $C$ there is a
    row $i\in R$ with $\sum_{j\in C}M_{ij}\sigma(j)\le u$.
    Then there is a distribution $\tau$ on $R$ such that
    \[
        \sum_{i\in R}\tau(i)M_{ij}\le u
        \qquad\text{for all }j\in C.
    \]
    The statement also holds with both inequalities reversed.
\end{lemma}
\end{samepage}

\begin{proof}
    Choose a vector $z$ in the convex hull of the rows of $M$ that
    minimizes
    \[
        F(z)=\sum_{j\in C}\bigl(\max\{z_j-u,0\}\bigr)^2.
    \]
    Such a vector exists by compactness. Put $w_j=\max\{z_j-u,0\}$.
    For any row $y$, the segment from $z$ to $y$ lies in the convex
    hull. Thus the right derivative of $F(z+s(y-z))$ at $s=0$ is
    nonnegative, giving $2w\cdot(y-z)\ge0$.

    If $w\ne0$, then every row $y$ satisfies
    \[
        w\cdot y\ge w\cdot z=u\sum_{j\in C}w_j+\sum_{j\in C}w_j^2
        >u\sum_{j\in C}w_j.
    \]
    This contradicts the hypothesis for the distribution obtained by
    normalizing $w$. Hence $z_j\le u$ for all $j$. The coefficients
    of any expression of $z$ as a convex combination of the rows
    give the desired distribution $\tau$. Applying the result to
    $-M$ and $-u$ proves the reverse form.
\end{proof}

\paragraph{Sampling.}
Our sampling argument follows the double-sampling method for
$\varepsilon$-nets~\cite{HW}. We need a lower bound on the sample
count of each large set and an upper bound for each sufficiently
small set.

The \emph{trace} of a set $R\subseteq\Omega$ on a sequence
$T=(v_1,\ldots,v_q)$ in $\Omega$ is the set of positions $i$ such
that $v_i\in R$. We allow repetitions and count positions separately.
For an integer $d\ge1$ and a real number $0<\lambda\le1$, define
\[
    \net(d,\lambda)=\lceil x\rceil\,\lceil\log_2 x\rceil,
    \qquad x=\frac{1024d}{\lambda}.
\]

\begin{lemma}\label{sample}
    Fix an integer $d\ge1$ and a real number $0<\lambda\le1$.
    Let $\mathcal R$ be a family of subsets of a finite set $\Omega$.
    Suppose that on every sequence of $q$ elements of $\Omega$, the
    members of $\mathcal R$ have at most $(q+1)^d$ distinct traces,
    for every integer $q\ge0$. For every distribution $\pi$ on $\Omega$,
    there is a sequence of $s=\net(d,\lambda)$ elements of $\Omega$
    such that the trace size $j(R)$ of each $R\in\mathcal R$ satisfies
    \[
        \pi(R)\ge\lambda\quad\Longrightarrow\quad
        j(R)\ge s\lambda/2\quad\Longrightarrow\quad
        \pi(R)\ge\lambda/8.
    \]
    In particular, the sequence meets every set in $\mathcal R$
    of measure at least $\lambda$.
\end{lemma}

\begin{proof}
    Draw two independent sequences of length $s$, sampling each
    entry independently from $\pi$. Let $j_1(R)$ and $j_2(R)$ be the
    two trace sizes of $R$. Call the first sample bad if some
    $R\in\mathcal R$ violates either implication.

    Fix a bad first sample and choose a witnessing set $R$ using
    that sample alone. Write $j_i=j_i(R)$. Conditional on the first
    sample, $j_2$ is binomial with mean $\beta=s\pi(R)$ and variance
    at most $\beta$. We consider the two possible violations.
    \begin{itemize}
        \item If $\pi(R)\ge\lambda$ and $j_1<s\lambda/2$, then
        $\beta\ge s\lambda\ge32$. Chebyshev's inequality gives
        $\Pr(|j_2-\beta|\ge\beta/4)\le16/\beta\le1/2$.
        Thus $j_2\ge3s\lambda/4$ with probability at least $1/2$.
        \item If $\pi(R)<\lambda/8$ and $j_1\ge s\lambda/2$, then
        $\beta<s\lambda/8$. By Markov's inequality, $j_2\le s\lambda/4$
        with probability at least $1/2$.
    \end{itemize}
    In the first case the larger count is at least $3/2$ times the
    smaller one on the stated event, and in the second it is at
    least twice the smaller one. Thus, with conditional probability
    at least $1/2$, the chosen set satisfies
    \begin{equation}\label{eq:discrepancy}
        \ell=j_1+j_2\ge s\lambda/2
        \qquad\text{and}\qquad |j_1-j_2|\ge\ell/5.
    \end{equation}
    Consequently, the probability of a bad first sample is at most
    twice the probability that \emph{some} set satisfies
    \eqref{eq:discrepancy}.

    To bound the latter probability, independently swap the two
    entries at each position with probability $1/2$. These swaps
    preserve the joint distribution of the samples. Condition on
    the two sequences before the swaps and fix a trace of size
    $\ell\ge s\lambda/2$ on their concatenation. The difference $Z$
    between the two counts after the swaps is a sum of at most $\ell$
    independent uniform signs. Indeed, a position contributes a sign
    if exactly one of its entries lies in the set and zero otherwise.
    For $u>0$, the inequality $\cosh u\le e^{u^2/2}$ gives
    $\mathbb E e^{uZ}\le e^{\ell u^2/2}$. Applying Markov's inequality
    with $u=1/5$ and using symmetry, we obtain
    \[
        \Pr(|Z|\ge\ell/5)
        \le 2\exp(-u\ell/5+\ell u^2/2)=2e^{-\ell/50}.
    \]
    A union bound over the at most $(2s+1)^d$ traces gives an upper
    bound of $2(2s+1)^d e^{-s\lambda/100}$ for the probability that
    some set satisfies \eqref{eq:discrepancy} after the swaps.
    The same bound holds unconditionally before the swaps.

    Finally, $x=1024d/\lambda\ge1024$, so $2s+1\le x^3$ and
    $s\lambda\ge1024d\log_2 x$. The probability that the first
    sample is bad is therefore at most
    \[
        4(2s+1)^d e^{-s\lambda/100}
        \le4x^{(3-10.24/\ln 2)d}<1.
    \]
    A sample with the required properties exists.
\end{proof}

\paragraph{Candidate sets.}
Let $t\ge3$ and let $G$ be a nonempty $P_t$-free graph. For
$U\subseteq V(G)$, write $G[U]$ for the subgraph induced by $U$,
$G-U$ for $G[V(G)\setminus U]$, and $N(U)$ for the set of vertices
outside $U$ with a neighbor in $U$. Write $N(v)=N(\{v\})$ and call
$N(v)\cup\{v\}$ the closed neighborhood of $v$. We
identify a component with its vertex set. Two vertices \emph{see}
each other if they are adjacent.

Set
\[
    a=\frac{1}{10^6t^3},\qquad c=\frac{a}{96},\qquad
    \xi=10^{-4},\qquad d_0=2t+2,
\]
and put $m=\net(d_0,8c)$ and $M=\net(2d_0,c\xi)$.
For a sequence $T$ of vertices and blanks, let $j_T(v)$ count the
positions occupied by neighbors of $v$. A blank contributes nothing
to any count. Each sequence $T$ of length $m$ defines a
\emph{threshold set}
\[
    X_T=\{v\in V(G):j_T(v)\ge4cm\}.
\]
The \emph{candidate family} $\C$ consists of all singletons, all
nonempty common neighborhoods $N(x)\cap N(y)$ with $x\ne y$, and
all nonempty threshold sets $X_T$. This definition uses only $G$
and $t$.

A sequence partitions $V(G)$ into \emph{cells} by placing two
vertices in the same cell if their open neighborhoods have identical
traces on the sequence. Put
\[
    J=(M+1)^{d_0},\qquad
    d_1=d_0\lceil\log_2(m+3)\rceil+1.
\]
For the structural arguments through Section~\ref{sec:forget},
fix a proper $3$-coloring $f$ of $G$. A set is
\emph{monochromatic} if all its vertices receive the same color under $f$.

\begin{lemma}\label{trace}
    Let $G$ be a $3$-colorable $P_t$-free graph.
    On any sequence of $q\ge0$ vertices, the open neighborhoods of
    $G$ have at most $(q+1)^{d_0}$ distinct traces. In particular,
    a sequence of at most $M$ vertices gives at most $J$ cells.

    Let $\mathcal B\subseteq\C$, let $\nu$ be a distribution on
    $\mathcal B$, and let $0<\lambda\le1$. There is a subfamily
    of at most $\net(d_1,\lambda)$ members of $\mathcal B$ whose
    union contains every vertex $v$ with
    $\nu(\{X\in\mathcal B:v\in X\})\ge\lambda$.
\end{lemma}

\begin{proof}
    First restrict the centers of the neighborhoods to one color
    class $A$ of $f$ and the sequence to another color class $B$.
    Suppose that some $t$ positions are shattered, meaning that all
    subsets of these positions occur as restrictions of traces.
    The vertices $y_1,\ldots,y_t$ at those positions must be distinct,
    since two occurrences of the same vertex cannot be separated.
    For $1\le i<t$, choose $x_i\in A$ adjacent to precisely $y_i$
    and $y_{i+1}$ among these $t$ vertices. The $x_i$ are distinct
    because their traces on the chosen positions differ. Since $A$
    and $B$ are stable sets,
    \[
        y_1,x_1,y_2,x_2,\ldots,y_{t-1},x_{t-1},y_t
    \]
    form an induced path on $2t-1$ vertices, contradicting the
    exclusion of $P_t$. By the Sauer--Shelah lemma~\cite{Sauer,Shelah},
    the number of traces on a sequence of $q$ vertices of $B$ is
    at most $\sum_{i=0}^{t-1}\binom qi\le(q+1)^t$.

    For an arbitrary sequence and a fixed color of the center, the
    trace omits all positions of that color. The restrictions to the
    other two colors determine the trace, so there are at most
    $(q+1)^{2t}$ possibilities for each fixed color of the center. For $q\ge1$,
    the three choices of color give at most
    $3(q+1)^{2t}\le(q+1)^{d_0}$ traces. The empty sequence has
    only one trace.

    For the covering assertion, consider the sets
    $\mathcal B_v=\{X\in\mathcal B:v\in X\}$ on the ground set
    $\mathcal B$. Fix a sequence of $q$ members of $\mathcal B$.
    For each nonsingleton in the sequence, fix a representation by
    a pair of vertices or by a sequence of length $m$. Concatenate
    these representations, omitting blanks. The resulting sequence
    has at most $(m+2)q$ vertices, and the trace of $N(v)$ on it
    determines membership of $v$ in every nonsingleton position.
    The singleton positions contribute at most $q+1$ patterns,
    one for each distinct singleton and one for all other vertices.

    Put $e=\lceil\log_2(m+3)\rceil$. For $q\ge1$, the binomial
    expansion gives $(q+1)^e\ge1+(2^e-1)q\ge1+(m+2)q$.
    This also holds for $q=0$. Thus the number of traces of the
    sets $\mathcal B_v$ is at most
    \[
        \bigl(1+(m+2)q\bigr)^{d_0}(q+1)
        \le(q+1)^{ed_0+1}=(q+1)^{d_1}.
    \]
    Lemma~\ref{sample} applied to these sets with distribution $\nu$
    gives a sequence meeting every $\mathcal B_v$ of measure at least
    $\lambda$. Removing repetitions gives the required subfamily.
\end{proof}

\section{Choosing a family of monochromatic sets}\label{sec:family}

For the fixed coloring $f$, we will choose a subfamily $\W$ of $\C$
and a partition $\Pi(X)$ of each $X\in\W$. The algorithm enumerates
$\C$ without computing $\W$ or its partitions.

For distributions $p$ and $q$ on $V(G)$, let
\[
    \adj(p,q)=\sum_{v\in V(G)}p(v)q(N(v)).
\]
This is the probability that two vertices drawn independently from $p$
and $q$ are adjacent. For a family $\mathcal B$ of vertex sets, put
$\|p\|_{\mathcal B}=\max_{X\in\mathcal B}p(X)$, with the convention
$\|p\|_{\emptyset}=0$. Set $\rho=c^2$.

Let $\D$ consist of the nonempty common neighborhoods $N(x)\cap N(y)$
with $f(x)\ne f(y)$. Every vertex in such a common neighborhood has
the third color. Let $\W_0$ consist of all singletons, all members
of $\D$, and all nonempty monochromatic threshold sets. Thus
$\D\subseteq\W_0\subseteq\C$, and every member of $\W_0$ is monochromatic.

We say that a distribution $r$ on $V(G)$ \emph{supports} a nonempty
vertex set $Y$ if $r$ is concentrated on one color class and
$r(N(v))\ge 1-\xi$ for every $v\in Y$. Write $\mathcal S(Y)$ for
the set of all such distributions. For any two fixed vertices of $Y$,
a vertex drawn from $r\in\mathcal S(Y)$ is adjacent to both with
probability at least $1-2\xi$.

\begin{lemma}\label{localize}
    Let $p$ and $q$ be distributions on $V(G)$ with $\adj(p,q)\ge a$
    and $\|q\|_{\D}\le\rho$. There is a set $X\in\W_0$ with
    $p(X)>\rho/c$ that admits a partition into at most $J$ nonempty
    parts such that, for each part $Y$, some $r\in\mathcal S(Y)$
    satisfies $r(U)\le q(U)/c$ for every $U\subseteq V(G)$.
\end{lemma}

\begin{proof}
    Since $f$ is a proper $3$-coloring, the six ordered pairs of
    distinct colors account for all of $\adj(p,q)$. Hence some ordered
    pair $(A,B)$ of distinct color classes satisfies
    \[
        \sum_{x\in A}p(x)q(N(x)\cap B)\ge a/6=16c.
    \]
    Let $B_0=\{y\in B:p(N(y)\cap A)\ge 4c\}$. The contribution from
    $B\setminus B_0$ is
    $\sum_{y\in B\setminus B_0}q(y)p(N(y)\cap A)\le 4c$, so
    \[
        \sum_{x\in A}p(x)q(N(x)\cap B_0)\ge 12c.
    \]
    Now let $A_0=\{x\in A:q(N(x)\cap B_0)\ge 8c\}$. The vertices
    in $A\setminus A_0$ contribute at most $8c$ to this last sum.
    Thus
    \[
        p(A_0)\ge\sum_{x\in A_0}p(x)q(N(x)\cap B_0)\ge 4c.
    \]

    For each vertex $z$ in the third color class, double counting gives
    \begin{align*}
        4c\,q(N(z)\cap B_0)
        &\le\sum_{y\in N(z)\cap B_0}q(y)p(N(y)\cap A)\\
        &=\sum_{x\in A}p(x)q(N(x)\cap N(z)\cap B_0)
        \le \rho.
    \end{align*}
    The first inequality follows from the definition of $B_0$. For
    the last, each $N(x)\cap N(z)$ is empty or belongs to $\D$, so
    its $q$-mass is at most $\rho$. It follows that
    $q(N(z)\cap B_0)\le \rho/(4c)=c/4$.

    Move all the $q$-mass outside $B_0$ to a blank symbol to obtain
    a distribution $\pi$ on $B_0\cup\{\text{blank}\}$. By
    Lemma~\ref{trace}, the sets $N(v)\cap B_0$ have at most
    $(k+1)^{d_0}$ distinct traces on any sequence of $k$ elements
    of this ground set, since blank positions belong to no trace.
    Applying Lemma~\ref{sample} to these sets with distribution $\pi$
    and threshold $8c$ gives a sequence $T$ of length
    $m=\net(d_0,8c)$ such that, for every $v\in V(G)$,
    \[
        q(N(v)\cap B_0)\ge 8c
        \ \Longrightarrow\ j_T(v)\ge 4cm
        \ \Longrightarrow\ q(N(v)\cap B_0)\ge c.
    \]
    The first implication gives $A_0\subseteq X_T$. The second
    excludes all vertices of $B$, since $B$ is stable, and all
    vertices of the third color class, by the bound $c/4$ above.
    Thus $X=X_T$ is a subset of $A$ with $p(X)\ge 4c>\rho/c$.
    In particular, $X\in\W_0$.

    To partition $X$, consider all symmetric differences of two open
    neighborhoods. Each trace of a symmetric difference is determined
    by the two neighborhood traces. Hence Lemma~\ref{trace} bounds the
    number of such traces on any sequence of $k$ vertices by
    $(k+1)^{2d_0}$. By Lemma~\ref{sample} with distribution $q$ and
    threshold $c\xi$, there is a sequence $\sigma$ of
    $M=\net(2d_0,c\xi)$ vertices that meets every such difference
    of $q$-mass at least $c\xi$. Consequently, vertices $x$ and $v$
    in the same cell of $\sigma$ satisfy
    $q(N(x)\mathbin{\triangle}N(v))<c\xi$.

    The nonempty intersections of $X$ with the cells of $\sigma$
    partition $X$ into at most $(M+1)^{d_0}=J$ parts. Fix a part $Y$
    and a vertex $x_0\in Y$. Put $B'=N(x_0)\cap B_0$ and let $r$ be
    the distribution obtained by conditioning $q$ on $B'$. Since
    $x_0\in X$, we have $q(B')\ge c$, so $r(U)\le q(U)/c$ for every
    $U\subseteq V(G)$. For every $v\in Y$,
    \[
        1-r(N(v))
        =\frac{q(B'\setminus N(v))}{q(B')}
        \le\frac{q(N(x_0)\mathbin{\triangle}N(v))}{q(B')}
        <\xi.
    \]
    Since $r$ is concentrated on $B$, it belongs to $\mathcal S(Y)$.
\end{proof}

\paragraph{Deletion and the choice of partitions.}
Call a member of $\W_0$ \emph{protected} if it is a singleton or
belongs to $\D$. At stage $i$, call a nonempty set $Y$
\emph{admissible} if, for every distribution $q$ on $V(G)$ with
$\|q\|_{\W_i}\le\rho$, there exists $r\in\mathcal S(Y)$ with
$\adj(r,q)<a$.

Begin at stage $0$. If some unprotected $X\in\W_i$ has no partition
into at most $J$ nonempty admissible parts, choose one such $X$, set
$\W_{i+1}=\W_i\setminus\{X\}$, and proceed to stage $i+1$. Otherwise,
stop. If $X$ is deleted in passing from $\W_{k-1}$ to $\W_k$, then
every partition of $X$ into at most $J$ nonempty parts has a part $Y$
for which some distribution $s$ on $V(G)$ satisfies
\[
    \|s\|_{\W_{k-1}}\le\rho
    \qquad\text{and}\qquad
    \adj(r,s)\ge a\quad\text{for every }r\in\mathcal S(Y).
\]
This is precisely the negation of admissibility for that part at stage
$k-1$.

Each deletion reduces the size of the family, so the process terminates
at some stage $\ell$. Write $\W=\W_\ell$. For each unprotected
$X\in\W$, fix a partition $\Pi(X)$ into at most $J$ nonempty parts
admissible at stage $\ell$. For each protected $X$, put
$\Pi(X)=\{X\}$.

We now show that two independent vertices are unlikely to be adjacent
if their distributions assign little mass to each member of $\W$.
We prove a stronger statement in which the distributions are tested
against families at different stages. This allows us to apply
Lemma~\ref{localize} without accumulating factors of $1/c$.

\begin{lemma}\label{descent}
    For all $0\le i,j\le\ell$ and all distributions $p,q$ on $V(G)$,
    \[
        \|p\|_{\W_i}\le\rho/c,\quad \|q\|_{\W_j}\le\rho
        \quad\Longrightarrow\quad
        \adj(p,q)<a.
    \]
\end{lemma}

\begin{proof}
    Suppose otherwise and choose a counterexample minimizing $i+j$.
    Since $\D\subseteq\W_j$, Lemma~\ref{localize} gives a set
    $X\in\W_0$ with $p(X)>\rho/c$ and a partition of $X$ into at
    most $J$ nonempty parts. For each part $Y$, the distribution
    $r_Y\in\mathcal S(Y)$ supplied by the lemma satisfies
    \[
        \|r_Y\|_{\W_j}\le \|q\|_{\W_j}/c\le\rho/c.
    \]
    Since $\|p\|_{\W_i}\le\rho/c$, we have $X\notin\W_i$. Thus
    $X$ was deleted in passing from $\W_{k-1}$ to $\W_k$ for some
    $1\le k\le i$. Applying the deletion condition to this partition,
    we obtain a part $Y$ and a distribution $s$ with
    $\|s\|_{\W_{k-1}}\le\rho$ and $\adj(r,s)\ge a$ for every
    $r\in\mathcal S(Y)$. In particular, $\adj(r_Y,s)\ge a$.
    Hence $(r_Y,s)$ is a counterexample with indices $(j,k-1)$.
    Since $j+k-1<i+j$, this contradicts minimality.
\end{proof}

Taking $i=j=\ell$ and $p=q$ in Lemma~\ref{descent} shows that
$\adj(q,q)<a$ whenever $\|q\|_{\W}\le\rho$, since $\rho\le\rho/c$.
The lemma also gives a cover of the vertices whose neighborhoods have
large $q$-mass.

\begin{corollary}\label{heavy}
    Let $q$ be a distribution on $V(G)$ with $\|q\|_{\W}\le\rho$.
    Then $H=\{v\in V(G):q(N(v))\ge a\}$ can be covered by at most
    $\net(d_1,\rho)$ members of $\W$.
\end{corollary}

\begin{proof}
    We may assume that $H\ne\emptyset$. Every distribution $p$ on $H$,
    extended by zero outside $H$, satisfies $\adj(p,q)\ge a$.
    By Lemma~\ref{descent} with $i=j=\ell$, some member of $\W$ has
    $p$-mass greater than $\rho/c\ge\rho$. Apply the reverse form of
    Lemma~\ref{minimax} with threshold $\rho$ to the incidence matrix
    with rows indexed by $\W$ and columns indexed by $H$. We obtain
    a distribution $\nu$ on $\W$ satisfying
    $\nu(\{X\in\W:v\in X\})\ge\rho$ for each $v\in H$.
    Lemma~\ref{trace} now gives the desired cover.
\end{proof}

\section{Separating a collection of monochromatic sets}\label{sec:balance}

We assign weights to parts of the partitions from Section~\ref{sec:family}.
A component receives the full weight of each part it meets, even if it
contains only one vertex of that part. We will prescribe colors on a
bounded number of whole members of $\W$ so that, after propagation,
each remaining component misses a fixed fraction of the total weight.

\paragraph{Propagation from a partial coloring.}
Propagation itself works on any graph, whether or not it is
$3$-colorable. Let $S\subseteq V(G)$ and $g\colon S\to\{1,2,3\}$.
Start with the vertices
of $S$ colored according to $g$ and all other vertices uncolored.
Apply the following steps in order.
\begin{enumerate}
    \item If two colored vertices are adjacent or an uncolored
    vertex has neighbors of all three colors, report failure and stop.
    \item If an uncolored vertex has two colored neighbors with different colors,
    give it the third color, and return to step~1.
    We call the two colored neighbors a \emph{forcing pair} for the chosen vertex.
    \item Otherwise, report success and return the pair $(D,p)$, where
    $D$ is the set of colored vertices and $p$ is their coloring.
\end{enumerate}
Each execution of the coloring rule adds a vertex, so the procedure
terminates. An \emph{order of propagation} records the vertices colored
in a run. It lists $S$ first in any order, followed by the other vertices
in the order in which they receive their colors. 

\begin{lemma}\label{lem:propagation}
Let $S\subseteq V(G)$.
\begin{enumerate}
    \item[(1)] For every $g\colon S\to\{1,2,3\}$, either all orders of
    propagation from $(S,g)$ fail or all succeed and return the same
    pair $(D,p)$, called the \emph{closure} of $(S,g)$.
    \item[(2)] If $f$ is a proper $3$-coloring of $G$, propagation
    from $(S,f|_S)$ succeeds. Writing $D_f(S)$ for the resulting vertex
    set, the returned coloring is $f|_{D_f(S)}$.
    \item[(3)] For every such $f$ and every $T$ with
    $S\subseteq T\subseteq V(G)$, we have $D_f(S)\subseteq D_f(T)$.
\end{enumerate}
\end{lemma}

\begin{proof}
Call a proper partial coloring $(D,p)$ \emph{closed} if every vertex
outside $D$ sees at most one color in $D$. Suppose that $(D,p)$ is
closed, $S\subseteq D$, and $p|_S=g$. We show that every run from
$(S,g)$ succeeds and that its coloring remains a restriction of $p$
throughout.

This holds for the initial coloring. 
Suppose that all vertices colored
so far belong to $D$ and agree with $p$. There is no monochromatic edge,
and no vertex can see all three colors. Indeed, a vertex in $D$ cannot
see its own color in $D$, and a vertex outside $D$ sees at most one color
there. Thus step~1 cannot report failure. If step~2 colors a vertex $v$,
its forcing pair lies in $D$ and has different colors under $p$.
Since $(D,p)$ is closed, $v$ belongs to $D$. The only possible color
for $v$ is $p(v)$. This proves the assertion by induction.

Every successful run returns a closed coloring. If one run succeeds,
the assertion applied to its output shows that every run succeeds.
Applying the assertion in both directions to any two outputs shows
that they coincide, proving~(1). Taking $(D,p)=(V(G),f)$ proves~(2).
Finally, the closure of $(T,f|_T)$ is a closed extension of $(S,f|_S)$
by~(2). Applying the assertion to this extension proves~(3).
\end{proof}

For a family $\mathcal T$ of vertex sets, write
$D_f(\mathcal T)=D_f(\bigcup\mathcal T)$. Put
\[
    \theta=10^{-6},\qquad \lambda=\theta\rho,\qquad
    h=\net(d_1,\lambda).
\]

\begin{theorem}\label{balance}
Let $t\ge3$, let $G$ be a nonempty $P_t$-free graph with a proper
$3$-coloring $f$, and let $\W$ and $\Pi$ be as in
Section~\ref{sec:family} for this coloring. Let $\mu$ be a probability
distribution on a nonempty finite index set $I$. For each $i\in I$,
choose $A_i\in\W$ and $X_i\in\Pi(A_i)$, allowing repetitions.
Then there is a family $\mathcal Z\subseteq\W$ of at most $h$ members such
that every component $K$ of $G-D_f(\mathcal Z)$ satisfies
\[
    \mu\bigl(\{i\in I:X_i\cap K\ne\emptyset\}\bigr)\le 1-\theta.
\]
\end{theorem}

\begin{proof}
Suppose that for every such $\mathcal Z$, some component of
$G-D_f(\mathcal Z)$ meets parts of total weight greater than $1-\theta$,
counting each index separately. We will construct connected vertex sets
$Q_1,\ldots,Q_t$ such that consecutive sets intersect and nonconsecutive
sets are disjoint and anticomplete to each other. Their union will
contain an induced $P_t$.

\proofstep{Step 1. Choosing paths between random parts}
A \emph{rule} $R$ assigns to each ordered pair $(i,i')\in I^2$ either
a failure symbol or an induced path from a vertex of $X_i$ to a vertex of
$X_{i'}$. A path may consist of a single vertex. For a rule $R$ and
a set $Y\in\W$, draw $i,i'$ independently from $\mu$. Charge $\rho$
if the rule fails and $|V(P)\cap Y|/|V(P)|$ if it selects a path $P$.
Let $\mathbf M(R,Y)$ be the expected charge.

Fix a distribution $\nu$ on $\W$. By Lemma~\ref{trace}, some family
$\mathcal Z\subseteq\W$ of at most $h$ members covers all vertices $v$
with $\nu(\{Y\in\W:v\in Y\})\ge\lambda$. By assumption, a component
$K$ of $G-D_f(\mathcal Z)$ meets parts of total weight greater than
$1-\theta$. If both $X_i$ and $X_{i'}$ meet $K$, choose a shortest
path in $G[K]$ between $X_i\cap K$ and $X_{i'}\cap K$. Otherwise,
report failure. This defines a rule $R$ that fails with probability
less than $2\theta$. Every vertex of a chosen path lies outside
$\bigcup\mathcal Z$, so it belongs to a random $Y$ drawn from $\nu$
with probability less than $\lambda$. Averaging over the vertices
of the path and then over the two indices gives
\[
    \sum_{Y\in\W}\nu(Y)\mathbf M(R,Y)
    \le 2\theta\rho+\lambda=3\theta\rho.
\]
The matrix $\mathbf M$ is finite. Lemma~\ref{minimax} gives a distribution
$\tau$ on rules for which the expected charge is at most $3\theta\rho$
for every $Y\in\W$.

In an \emph{unrestricted trial}, draw $i,i'$ independently from $\mu$
and a rule independently from $\tau$. Write $\Pr_0$ for probabilities
in this experiment. The failure probability $\delta$ satisfies
$\rho\delta\le3\theta\rho$, so $\delta\le3\theta<1$.
Conditional on success, choose a vertex uniformly from the selected
path and let $q$ be its distribution. The expected charge for $Y\in\W$
is then
\[
    \rho\delta+(1-\delta)q(Y)\le3\theta\rho.
\]
Thus $q(Y)\le\rho(3\theta-\delta)/(1-\delta)\le\rho$ for every
$Y\in\W$.
In particular, $q(v)\le\rho$ for each vertex $v$, as $\W$ contains all
singletons. Since $\rho\le\rho/c$, Lemma~\ref{descent} gives
$\adj(q,q)<a$.

\proofstep{Step 2. Joining consecutive paths}
Let $H=\{v:q(N(v))\ge a\}$. By Corollary~\ref{heavy}, we can cover $H$
by a family $\mathcal Z_H\subseteq\W$ of at most
$\net(d_1,\rho)\le h$ members. Whenever $A_i$ is a protected
nonsingleton, fix a representation
\[
    X_i=A_i=N(y_i)\cap N(z_i),\qquad f(y_i)\ne f(z_i).
\]
Discard $i$ if $A_i$ is a singleton contained in $H$ or if $A_i$ is
a protected nonsingleton with $y_i,z_i\in H$. In each case
$X_i\subseteq D_f(\mathcal Z_H)$. In the second case, both defining
vertices are colored and force every common neighbor that is still
uncolored. Some component of $G-D_f(\mathcal Z_H)$ meets parts of
total weight greater than $1-\theta$, so the discarded indices have
total weight less than $\theta$.

For each remaining $i$, choose a distribution $r_i$ on $V(G)$.
If $A_i$ is a singleton, put all the mass on its vertex.
If $A_i$ is a protected nonsingleton, put all the mass on one of
$y_i,z_i$ outside $H$. In both cases $\adj(r_i,q)<a$ by the definition
of $H$. If $A_i$ is unprotected, use the admissibility of $X_i$
and $\|q\|_{\W}\le\rho$ to choose $r_i\in\mathcal S(X_i)$ with
$\adj(r_i,q)<a$. In all three cases, $r_i$ is concentrated on a single
color class and satisfies
\[
    r_i(\{x\}\cup N(x))\ge 1-\xi\qquad\text{for every }x\in X_i.
\]

Group the remaining indices by the color class supporting $r_i$.
Some group $I'$ has mass $\alpha=\mu(I')\ge(1-\theta)/3>1/4$.
For each $j=0,\ldots,t$, draw $i_j$ from $\mu$ conditioned on $I'$
and then draw $w_j$ from $r_{i_j}$. Draw these pairs independently
across positions. Independently of the pairs, draw $t$ independent
rules $R_1,\ldots,R_t$ from $\tau$. In trial $j$, apply $R_j$ to
$(i_{j-1},i_j)$. If the rule selects a path $\Gamma_j$, put
\[
    Q_j=V(\Gamma_j)\cup\{w_{j-1},w_j\}.
\]
Figure~\ref{fig:process} shows the random inputs of two consecutive
trials. Write $\Pr$ for probabilities in this restricted experiment.

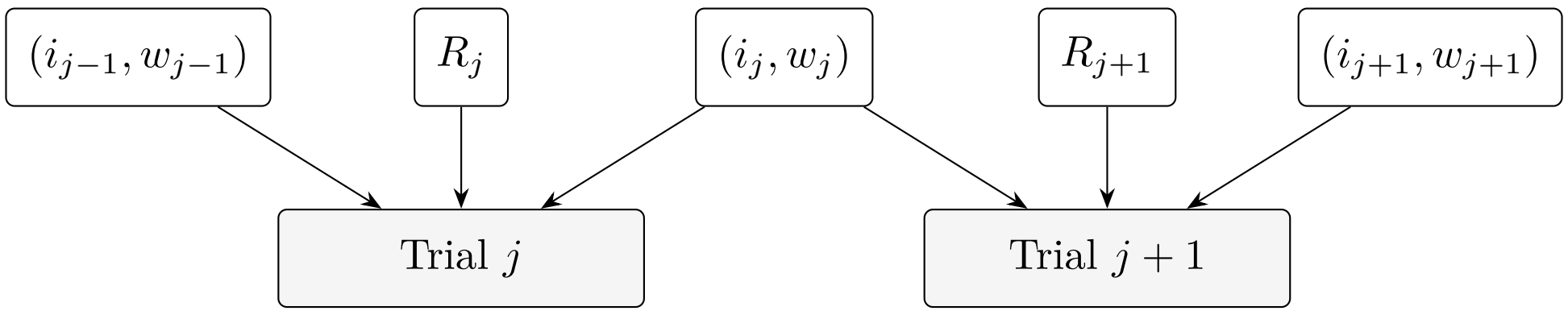
\begin{figure}[htbp]
\centering
\begin{tikzpicture}[
    input/.style={draw,rounded corners=2pt,minimum height=8mm,
                  inner xsep=5pt,font=\small},
    output/.style={draw,rounded corners=2pt,fill=black!4,
                   minimum height=8mm,minimum width=30mm,font=\small},
    >=Stealth]
    \node[input] (left)   at (-5.3,0) {$(i_{j-1},w_{j-1})$};
    \node[input] (ruleA)  at (-2.65,0) {$R_j$};
    \node[input] (shared) at (0,0) {$(i_j,w_j)$};
    \node[input] (ruleB)  at (2.65,0) {$R_{j+1}$};
    \node[input] (right)  at (5.3,0) {$(i_{j+1},w_{j+1})$};
    \node[output] (a) at (-2.65,-1.65) {Trial $j$};
    \node[output] (b) at (2.65,-1.65) {Trial $j+1$};
    \draw[->] (left) -- (a);
    \draw[->] (ruleA) -- (a);
    \draw[->] (shared) -- (a);
    \draw[->] (shared) -- (b);
    \draw[->] (ruleB) -- (b);
    \draw[->] (right) -- (b);
\end{tikzpicture}
\caption{The five inputs in the top row are independent. Consecutive
trials share the pair $(i_j,w_j)$. Nonconsecutive trials have disjoint
sets of inputs.}
\label{fig:process}
\end{figure}

Let $E_j$ be the event that trial $j$ fails or that, on success, at
least one added vertex lies outside the closed neighborhood of its
designated endpoint of $\Gamma_j$. The designated endpoints for $w_{j-1}$ and
$w_j$ are the first and last vertices of the path, respectively.
When both indices are restricted to $I'$, the probability of failure
is at most $\delta/\alpha^2\le48\theta$. Conditional on the indices and
the selected path, each of the two attachments fails with probability
at most $\xi$, by the bound on $r_i(\{x\}\cup N(x))$. Thus
\[
    \Pr(E_j)\le48\theta+2\xi<1/1000.
\]

\proofstep{Step 3. Bounding contacts between nonconsecutive trials}
Two vertex sets \emph{touch} if they intersect or an edge joins them.
For $1\le j<k\le t$ with $k-j\ge2$, let $E_{jk}$ be the event that
both paths exist and either their vertex sets touch or an added vertex
of one trial equals or is adjacent to a vertex of the other path.

To estimate $\Pr(E_{jk})$, independently sample a uniform vertex
from each successful path. These auxiliary samples are used only for
the estimate. For one unrestricted trial, let $F_v$ be the event that
the trial succeeds and its sample is $v$. Then $\Pr_0(F_v)=(1-\delta)q(v)$.
In a restricted trial the joint probability of success and sampling $v$
is
\[
    u(v)=\frac{\Pr_0(F_v,\ i\in I',\ i'\in I')}{\alpha^2}
    \le\frac{(1-\delta)q(v)}{\alpha^2}\le16q(v).
\]
Thus $\sum_v u(v)$ is the success probability in a restricted trial.

Trials $j$ and $k$ have disjoint sets of independent inputs. Hence
the probability that both trials succeed and their samples are equal
or adjacent is at most
\[
    16^2\left(\sum_v q(v)^2+\adj(q,q)\right)\le256(\rho+a).
\]
Conditional on any two paths that touch, the samples are equal or
adjacent with probability at least $1/t^2$. Indeed, there is at least
one pair of vertices witnessing the contact, and each path has fewer
than $t$ vertices because it is induced. The probability that both
paths exist and touch is therefore at most $256t^2(\rho+a)$.

Next compare $w_{j-1}$ or $w_j$ with $\Gamma_k$, dropping the
requirement that trial $j$ succeed. The added vertex is independent
of trial $k$. Its distribution $r$ is a convex combination of the
$r_i$ for $i\in I'$, so $\adj(r,q)<a$ and $\sum_v r(v)q(v)\le\rho$.
Since $u(v)\le16q(v)$, the probability that trial $k$ succeeds and
its sample equals or is adjacent to the added vertex is at most
$16(\rho+a)$. Given a path and an added vertex on or adjacent to it, the
sample detects the contact with probability at least $1/t$. Thus
each comparison contributes at most $16t(\rho+a)$. There are four
comparisons, two in each direction. It follows that
\[
    \Pr(E_{jk})\le(256t^2+64t)(\rho+a)<1/(1000t),
\]
where we used $\rho\le a=1/(10^6t^3)$.

\proofstep{Step 4. Avoiding all bad events}
We give the conditional probability argument of the Lov\'asz local
lemma~\cite{EL}. The independent variables are the pairs $(i_j,w_j)$
and the rules $R_j$. Call two distinct bad events neighbors if they
use a common variable. Each event involves at most two trials, and a
trial shares inputs only with its immediate predecessor and successor.
Thus every neighbor involves at least one of at most six trial positions.
Each position occurs in one event of the form $E_j$ and at most $t$
events of the form $E_{jk}$. Consequently, each event has at most six
neighbors of the first type and at most $6t$ of the second.

Assign $x_E=1/100$ to events $E_j$ and $x_E=1/(100t)$ to events
$E_{jk}$. Then $\Pr(E)\le x_E/2$ and the sum of $x_F$ over all
neighbors $F$ of $E$ is at most $12/100$. For a family $\mathcal A$
of bad events, let $B(\mathcal A)$ be the event that none of them
occurs. We prove by induction on $|\mathcal A|$ that
\[
    \Pr(B(\mathcal A))>0
    \quad\text{and}\quad
    \Pr(E\mid B(\mathcal A))\le x_E
    \quad\text{for every bad event }E\notin\mathcal A.
\]
The claim holds for the empty family. If $\mathcal A$ is nonempty,
remove any $F\in\mathcal A$ and use the induction hypothesis.
Since $x_F<1$, we obtain $\Pr(B(\mathcal A))>0$.

Fix $E\notin\mathcal A$ and partition $\mathcal A$ into the neighbors
$\mathcal B$ of $E$ and the remaining events $\mathcal R$.
The event $E$ is independent of $B(\mathcal R)$ because they use
disjoint variables. This proves the conditional bound if $\mathcal B$
is empty. Otherwise, $|\mathcal R|<|\mathcal A|$, so the induction
hypothesis and the union bound give
\[
    \Pr(B(\mathcal B)\mid B(\mathcal R))
    \ge 1-\sum_{F\in\mathcal B}x_F\ge 1/2.
\]
Consequently,
\[
    \Pr(E\mid B(\mathcal A))
    \le\frac{\Pr(E\mid B(\mathcal R))}
             {\Pr(B(\mathcal B)\mid B(\mathcal R))}
    \le 2\Pr(E)\le x_E.
\]
This completes the induction.

\proofstep{Step 5. Finding an induced path}
Fix an outcome avoiding all bad events. Since no $E_j$ occurs, each
$Q_j$ induces a connected graph, and $w_j\in Q_j\cap Q_{j+1}$ for
$1\le j<t$. Consider $j,k$ with $k-j\ge2$. The absence of $E_{jk}$ rules
out any contact involving a path vertex. No two added vertices are
adjacent, since they all have the same color. Nor can the same vertex
be added to both sets. Its attachment to $\Gamma_k$ would then give
a contact between an added vertex of $Q_j$ and $\Gamma_k$, contrary
to the absence of $E_{jk}$. Thus $Q_j$ and $Q_k$ are disjoint and
anticomplete.

The induced subgraph $F=G[\bigcup_{j=1}^t Q_j]$ is connected.
Since $t\ge3$, the sets $Q_1$ and $Q_t$ are disjoint. Give $w_0$
label~$1$ and $w_t$ label~$t$. Give each other vertex any label $j$
for which it belongs to $Q_j$. Adjacent vertices have labels differing
by at most one. A shortest $w_0$--$w_t$ path in $F$ therefore has at
least $t-1$ edges. It is induced in $F$ and hence in $G$, so its first
$t$ vertices induce a $P_t$, a contradiction.
\end{proof}

\section{Forgetting sets in boundary descriptions}\label{sec:forget}

We now bound the number of sets needed to describe a boundary at any
depth of the recursion. Suppose we have propagated from a family
$\mathcal Z$ using the colors of a fixed proper $3$-coloring $f$.
Within any remaining component $K$, only additional sets that meet
$K$ can affect propagation.

\begin{lemma}[Forgetting sets]\label{forget}
    Let $f$ be a proper $3$-coloring of a graph $G$, and let
    $\mathcal T$ and $\mathcal Z$ be families of subsets of $V(G)$.
    For a component $K$ of $G-D_f(\mathcal Z)$, put
    $\mathcal T_K=\{X\in\mathcal T:X\cap K\ne\emptyset\}$. Then
    \[
        D_f(\mathcal T\cup\mathcal Z)\cap K
        = D_f(\mathcal T_K\cup\mathcal Z)\cap K.
    \]
    Every component of $G-D_f(\mathcal T\cup\mathcal Z)$ contained in $K$
    remains a component of $G-D_f(\mathcal T_K\cup\mathcal Z)$.
\end{lemma}

\begin{proof}
    Write $D=D_f(\mathcal T\cup\mathcal Z)$ and
    $D'=D_f(\mathcal T_K\cup\mathcal Z)$. By Lemma~\ref{lem:propagation} (3),
    \[
        N(K)\subseteq D_f(\mathcal Z)\subseteq D'\subseteq D,
    \]
    where the first inclusion follows from the choice of $K$.

    To prove $D\cap K\subseteq D'$, consider any order of propagation
    from $B=\bigcup(\mathcal T\cup\mathcal Z)$ with initial coloring
    $f|_B$. We show by induction along this order that each vertex of
    $K$ colored in the process belongs to $D'$. This holds for every
    vertex of $B\cap K$, since any member of $\mathcal T$ containing
    such a vertex belongs to $\mathcal T_K$.

    Suppose now that a vertex $v\in K$ is forced by two previously
    colored neighbors $x,y$ with $f(x)\ne f(y)$. Each of $x$ and $y$
    belongs to $D'$, either by induction if it lies in $K$, or because
    it lies in $N(K)$ otherwise. Both receive their colors under $f$
    in the propagation that yields $D'$. This propagation cannot stop
    with $v$ uncolored, so $v\in D'$. This proves the equality.

    The two remaining graphs therefore induce the same subgraph on
    $K\setminus D=K\setminus D'$. Since both omit $N(K)$, no component
    of this subgraph can extend outside $K$ in either graph.
\end{proof}

\paragraph{Descriptions.}
For the rest of this section, fix $t\ge3$, a nonempty $P_t$-free graph
$G$, and a proper $3$-coloring $f$ of $G$. Use the family $\W$ and
the partitions $\Pi$ chosen for $f$ in Section~\ref{sec:family}.
A \emph{region} is a nonempty vertex set $U$ such that $G[U]$ is connected.

A \emph{description} of a region $U$ consists of a sequence
$(A_1,\ldots,A_r)$ of members of $\W$, with repetitions allowed, and
a nonempty subfamily $\mathcal T_i\subseteq\Pi(A_i)$ for each $i$.
Let $X$ be the union of the selected parts and $A$ the union of the
whole members, so that
\[
    X=\bigcup_{i=1}^r\bigcup_{Y\in\mathcal T_i}Y
    \qquad\text{and}\qquad
    A=\bigcup_{i=1}^r A_i.
\]
We require $U$ to be a component of both $G-D_f(X)$ and $G-D_f(A)$.
Since $U$ is connected and $D_f(X)\subseteq D_f(A)$, this is equivalent to
\[
    N(U)\subseteq D_f(X)
    \qquad\text{and}\qquad
    U\cap D_f(A)=\emptyset.
\]
Thus the selected parts suffice to determine the colors on the boundary,
and prescribing the whole members still leaves all of $U$ uncolored.
The algorithm will enumerate whole members and their colors. The selected
parts are used only in the proof.

\paragraph{Cost.}
Set
\[
    L_*=1+\lceil\log_2 J\rceil,\qquad
    b=\left\lceil\frac{4(h+1)L_*}{\theta}\right\rceil.
\]
Define $w(0)=0$ and $w(k)=1+(\ln k)/L_*$ for $1\le k\le J$.
The \emph{cost} of a description is $P=\sum_{i=1}^r w(k_i)$, where
$k_i=|\mathcal T_i|$. Since $1\le w(k)\le2$ for $1\le k\le J$, we have
$r\le P\le2r$. The empty sequence describes every component of $G$
at cost zero.

The following lemma gives a recursive step that preserves the cost bound.
We apply Lemma~\ref{forget} twice, first to compare propagation from
$X$ and $A$ inside $U$ after adding new prescriptions, and then to
discard selected parts separately for each child.

\begin{lemma}\label{step}
    Suppose a region $U$ has a description of cost at most $b$, with
    unions $X\subseteq A$ as above. There is a family
    $\mathcal Z\subseteq\W$ of at most $h+1$ members such that, with
    $Z=\bigcup\mathcal Z$, the set $S=U\cap D_f(A\cup Z)$ is nonempty
    and every component of $G[U\setminus S]$ has a description of cost
    at most $b$.
\end{lemma}

\begin{proof}
    Use the notation above for the given description. If $r>0$, apply
    Theorem~\ref{balance} to the index set
    \[
        I=\{(i,Y):1\le i\le r,\ Y\in\mathcal T_i\},
        \qquad \mu((i,Y))=\frac{1}{r k_i}.
    \]
    The member and part associated with $(i,Y)$ are $A_i$ and $Y$.
    Each position $i$ contributes mass $1/r$, so $\mu$ is a probability
    distribution even when a part occurs at several positions.
    We obtain a family $\mathcal Z_0\subseteq\W$ of at most $h$ members
    such that every component of $G-D_f(\mathcal Z_0)$ meets selected
    parts of total mass at most $1-\theta$, counted with multiplicity.
    If $r=0$, simply take $\mathcal Z_0=\emptyset$.

    Choose $u\in U$ and put $\mathcal Z=\mathcal Z_0\cup\{\{u\}\}$.
    Since $\W$ contains all singletons, $\mathcal Z\subseteq\W$ and
    $|\mathcal Z|\le h+1$. Define $Z$ and $S$ as in the statement.
    Then $u\in S$. If $S=U$, there is nothing more to prove.
    Otherwise, fix a component $V$ of $G[U\setminus S]$.

    \begin{claim}\label{clm:child}
        The set $V$ is a component of both $G-D_f(A\cup Z)$
        and $G-D_f(X\cup Z)$.
    \end{claim}
    \begin{subproof}[Proof of Claim~\ref{clm:child}]
        By the definition of $S$, the set $V$ is disjoint from
        $D_f(A\cup Z)$. Moreover,
        \[
            N(V)\subseteq N(U)\cup S\subseteq D_f(A\cup Z).
        \]
        Thus $V$ is a component of $G-D_f(A\cup Z)$.

        Now $U$ is a component of $G-D_f(X)$. Apply Lemma~\ref{forget}
        with $K=U$, taking $\{X\}$ as the initial family and
        $\{A,Z\}$ as the additional family. The union of all three sets is $A\cup Z$ because
        $X\subseteq A$. Of the two additional sets, only $Z$ meets $U$,
        since $A$ is disjoint from $U$ and $u\in Z\cap U$.
        As $V\subseteq U$, it remains a component of $G-D_f(X\cup Z)$.
    \end{subproof}

    Let $K$ be the component of $G-D_f(Z)$ containing $V$, which exists
    because $V$ is connected and $D_f(Z)\subseteq D_f(A\cup Z)$.
    At each position $i$, retain only the parts
    \[
        \mathcal T'_i=\{Y\in\mathcal T_i:Y\cap K\ne\emptyset\},
        \qquad k'_i=|\mathcal T'_i|.
    \]
    Omit $A_i$ if $k'_i=0$. Append each member of $\mathcal Z$ once
    and select all its parts. The resulting unions are
    \[
        X'=Z\cup\bigcup_{i=1}^r\bigcup_{Y\in\mathcal T'_i}Y
        \qquad\text{and}\qquad
        A'=Z\cup\bigcup_{i:\,k'_i>0} A_i.
    \]

    To verify that this is a description of $V$, apply Lemma~\ref{forget}
    to $K$ with the family $\mathcal Z$ and
    $\mathcal T=\bigcup_{i=1}^r\mathcal T_i$.
    Then $\mathcal T_K=\bigcup_{i=1}^r\mathcal T'_i$.
    Since $V$ is a component of $G-D_f(X\cup Z)$ contained in $K$ by Claim \ref{clm:child},
    it remains a component of $G-D_f(X')$. In particular,
    $N(V)\subseteq D_f(X')$. By Claim \ref{clm:child} again, $A'\subseteq A\cup Z$ implies
    $V\cap D_f(A')=\emptyset$. These are the two required conditions.

    It remains to bound the cost. Suppose first that $r>0$.
    Since $D_f(\mathcal Z_0)\subseteq D_f(Z)$, the set $K$ lies in a
    component of $G-D_f(\mathcal Z_0)$. The total mass of the retained
    parts from the original description thus satisfies
    \[
        \frac{1}{r}\sum_{i=1}^r\frac{k'_i}{k_i}\le 1-\theta,
        \qquad\text{so}\qquad
        \sum_{i=1}^r\left(1-\frac{k'_i}{k_i}\right)\ge r\theta.
    \]
    For $k'_i>0$, the inequality $-\ln x\ge1-x$ gives
    \[
        w(k_i)-w(k'_i)=\frac{-\ln(k'_i/k_i)}{L_*}
        \ge\frac{1-k'_i/k_i}{L_*}.
    \]
    The same lower bound holds for $k'_i=0$, since $w(k_i)\ge1$
    and $w(0)=0$. Summing over $i$ and using $P\le2r$ gives
    \[
        \sum_{i=1}^r\bigl(w(k_i)-w(k'_i)\bigr)
        \ge\frac{r\theta}{L_*}\ge\frac{\theta P}{2L_*}.
    \]
    This last bound also holds when $r=0$, as then $P=0$.
    Each of the at most $h+1$ new members costs at most two.
    Hence the cost of the description of $V$ is at most
    \[
        \left(1-\frac{\theta}{2L_*}\right)P+2(h+1)
        \le \left(1-\frac{\theta}{2L_*}\right)b+2(h+1)
        \le b,
    \]
    where the final inequality follows from $b\ge4(h+1)L_*/\theta$.
\end{proof}

\section{Dynamic programming}\label{sec:algorithm}

We now prove Theorem~\ref{main}. The input consists of a $P_t$-free
graph $G$ on $n$ vertices and a list assignment $L$. If $G$ is empty,
return the empty coloring. If $t\le2$, the graph is edgeless, so it
suffices to choose the least color in each list, rejecting if a
list is empty. Henceforth $t\ge3$ and $n\ge1$. We fix an ordering of the
vertices to make all choices deterministic.

\paragraph{Enumerating partial colorings.}
Construct $\C$ as in Section~\ref{sec:tests} by enumerating all
singletons, all pairs of distinct vertices, and all sequences of
length $m$ over $V(G)$ and one blank symbol. Discard empty sets.
For $k\in\{b,b+h+1\}$, construct a family $\CP_k$ of partial
colorings as follows.

Choose at most $k$ members of $\C$ and assign one color to each
chosen member. Allow the empty choice. Discard the choice if two
intersecting members are assigned different colors. Otherwise, the
assignments define a map $g_0$ on the union $D_0$ of the chosen
sets. Run propagation from $(D_0,g_0)$ in $G$. If it succeeds with
output $(D,g)$ and $g(v)\in L(v)$ for every $v\in D$, include
$(D,g)$ in $\CP_k$. Discard the choice in all other cases.

This enumeration uses no information about a solution $f$. For the
correctness proof, suppose that an $L$-coloring $f$ exists and let
$\W$ be the family chosen for $f$ in Section~\ref{sec:family}.
Since $\W\subseteq\C$ and its members are monochromatic under $f$,
Lemma~\ref{lem:propagation}(2) implies
that for every $\mathcal T\subseteq\W$ with $|\mathcal T|\le k$,
\begin{equation}\label{eq:enumeration}
    \bigl(D_f(\mathcal T),f|_{D_f(\mathcal T)}\bigr)\in\CP_k.
\end{equation}

\paragraph{States.}
For each $(D,g)\in\CP_b$ and each component $U$ of $G-D$, create
the {\em state} $(U,p)$ with $p=g|_{N(U)}$. This restriction is defined
because $N(U)\subseteq D$. Merge states with the same $U$ and the
same $p$. At $(U,p)$ we seek an $L$-coloring $h_U$ of $G[U]$
\emph{compatible} with $p$, meaning that $h_U(u)\ne p(v)$ for every
edge $uv$ with $u\in U$ and $v\in N(U)$.

\paragraph{Transitions.}
Process states in increasing order of $|U|$.  For the state $(U,p)$,
try each $(D,g)\in\CP_{b+h+1}$.  Put $S=U\cap D$ and skip the trial
if $S=\emptyset$.  Use only the colors of $g$ on $S$, keeping the
prescribed boundary colors $p$.

Mark $(U,p)$ \emph{successful} if there exists $(D,g)\in\CP_{b+h+1}$
with $S=U\cap D\ne\emptyset$ such that both of the following hold.
\begin{enumerate}
    \item The map $q=p\cup(g|_S)$ is a proper $L$-coloring of
    $G[N(U)\cup S]$.
    \item For every component $V$ of $G[U\setminus S]$, the pair
    $(V,q|_{N(V)})$ is a state and is marked successful.
\end{enumerate}
Every such child $V$ satisfies $|V|<|U|$, since $S\ne\emptyset$, and
$N(V)\subseteq S\cup N(U)$, so the state $(V,q|_{N(V)})$ has already
been processed.
When $S=U$, there is no child to check, so condition~2 is vacuous; in
particular this covers all states with $|U|=1$.
For each successful state, store one passing trial $(D,g)$, the coloring
$g|_S$, and pointers to its child states.

\paragraph{Output.}
The empty choice gives $(\emptyset,\emptyset)\in\CP_b$, so each
component $C$ of $G$ has a state $(C,\emptyset)$. If any of these
states is unsuccessful, report that no $L$-coloring exists.
Otherwise, start at these states and recursively follow the stored
pointers, assigning the stored colors on each set $S$.

\begin{proposition}[Soundness]\label{sound}
If a state $(U,p)$ is marked successful, then there
is an $L$-coloring $h_U$ of $G[U]$ such that $h_U$ is compatible with $p$
on every edge between $U$ and $N(U)$.
\end{proposition}

\begin{proof}
    Induct on $|U|$. Success means that there is $(D,g)\in\mathcal{P}_{b+h+1}$
such that $S=U\cap D\ne\emptyset$, $q=p\cup(g|_S)$ is a proper coloring of
$G[N(U)\cup S]$ respecting the lists, and for every component $V$ of
$G[U\setminus S]$ the substate $(V,q|_{N(V)})$ is successful. By the
induction hypothesis, each $V$ has a compatible coloring $h_V$ compatible
with $q|_{N(V)}$. Since $N(V)\subseteq S\cup N(U)$, $h_V$ is compatible
with $q$ on the edges between $V$ and $N(V)$; distinct components
$V,V'$ have no edges between them; and on $S$ we use $g|_S$. Combining
$g|_S$ with the $h_V$ yields $h_U$, which is compatible with $p$ (every
$U$--$N(U)$ edge goes through $S$ or through a child component, and both
are satisfied).
\end{proof}

\begin{proposition}[Completeness]\label{complete}
    Let $f$ be an $L$-coloring of $G$. If a region $U$ has a
description of cost at most $b$ (with respect to the family $\mathcal W$
for $f$), then the pair $(U,f|_{N(U)})$ is a state and marked successful.
\end{proposition}

\begin{proof}
    Induct on $|U|$. Let $\mathcal T$ consist of the distinct whole members
occurring in that description. Since the cost of this description is at most $b$, $|\mathcal T|\le b$. Since $U$ is a
component of $G-D_f(\mathcal T)$, $(U,f|_{N(U)})$ is a state (coming
from $\mathcal{P}_b$). Take $\mathcal Z$ from Lemma~\ref{step}. Then
$\mathcal T\cup\mathcal Z$, colored according to $f$, gives a trial
$(D,g)\in\mathcal{P}_{b+h+1}$ with $S=U\cap D\ne\emptyset$, $g$ agrees
with $f$ on $S$, and $q=f|_{N(U)\cup S}$ is proper. Every component $V$
of $U\setminus S$ has a description of cost at most $b$ by Lemma \ref{step}, so by the
induction hypothesis $(V,f|_{N(V)})$ is a state and marked successful. Since
$N(V)\subseteq S\cup N(U)$, $q$ agrees with $f$ and the requested
substate is exactly $(V,f|_{N(V)})$, the trial $(D,g)$ makes
$(U,f|_{N(U)})$ successful.
\end{proof}

\begin{proof}[Proof of Theorem~\ref{main}]
By Proposition~\ref{sound}, acceptance yields an $L$-coloring of
each component and hence of $G$. Conversely, if $G$ admits an
$L$-coloring $f$, the empty description has cost zero for every
component of $G$. Proposition~\ref{complete} therefore guarantees
acceptance. During reconstruction, the sets $S$ assigned colors at
the visited states are nonempty and pairwise disjoint, since the
children partition the remaining vertices of their parent. Thus
reconstruction visits at most $n$ states.

\proofstep{Running time}
Put $N=n+2$. Counting repetitions, the number of candidates is at most
\[
    C_0=n+n^2+(n+1)^m\le N^{2m+4}.
\]
Use $k$ ordered slots, each empty or containing a candidate and one
of three colors. This enumerates every required choice, including
the empty choice. Even counting rejected trials, there are at most
$(1+3C_0)^k\le N^{(2m+6)k}$ choices. Forming the sets, propagating
colors, and checking the lists for any one choice take time
polynomial in $N$.

Set $P_0=N^{(2m+6)(b+h+1)}$. Each family $\CP_k$, for $k\in \{b,b+h+1\}$, has size at most
$P_0$. There are at most $nP_0$ states before merging, and a state
can be encoded by its vertex set and its boundary colors in $O(n)$
bits. 
Even pairwise comparison of all pairs of states suffices to merge
duplicates: there are at most $nP_0$ states, so at most
$O(n^2P_0^2)$ pairs, and comparing two keys (bit vectors of length
$O(n)$) takes time $O(n)$.  Thus merging takes time
$O(n^3P_0^2)$.
Each state tries at most $P_0$ partial colorings, and each trial
requires at most $n$ child lookups.  A linear scan for each lookup
compares the key against at most $nP_0$ states and takes time
$O(n^2P_0)$.  With at most $nP_0$ states and hence at most
$n^2P_0^2$ lookups, the total time is $O(n^4P_0^3)$.

By the definition of $\net$, we have
$m,M=O(t^4\log t)$. Consequently $d_1,L_*=O(t\log t)$.
Since $\lambda^{-1}=(\theta c^2)^{-1}=O(t^6)$, we obtain
\[
    h=O(t^7\log^2 t),\qquad b=O(t^8\log^3 t),\qquad
    (2m+6)(b+h+1)=O(t^{12}\log^4 t).
\]
The integer $J$ has $O(t\log t)$ bits. All ceilings of binary
logarithms can be computed by integer comparisons with powers of
two, and threshold tests use rational arithmetic. The algorithm
never computes the probability distributions, the family $\W$,
its partitions, or the real-valued costs of descriptions.
Thus it is deterministic and runs in time
$(n+2)^{O(t^{12}\log^4 t)}$ for $t\ge3$.
\end{proof}

\end{document}